\documentclass[11pt,letterpaper]{article}
\usepackage[letterpaper,left=.92in,right=.92in,top=.82in,bottom=.82in,footskip=30pt]{geometry}
\usepackage[T1]{fontenc}
\usepackage{lmodern}
\ifdefined\pdfglyphtounicode
  \pdfglyphtounicode{summationdisplay}{2211 FE02}
  \pdfglyphtounicode{uniondisplay}{22C3 FE02}
  \pdfglyphtounicode{parenleftBigg}{0028 FE04}
  \pdfglyphtounicode{parenrightBigg}{0029 FE04}
  \pdfglyphtounicode{braceleftBigg}{007B FE04}
\fi
\usepackage{amsmath,amssymb,amsthm,bm,microtype}
\usepackage{multicol,xcolor,indentfirst,enumitem,needspace}
\definecolor{termred}{RGB}{171,18,58}
\usepackage[colorlinks=true,linktoc=all,linkcolor=blue,citecolor=blue,urlcolor=blue,bookmarksnumbered=true]{hyperref}
\usepackage{bookmark}
\newtheorem{theorem}{Theorem}[section]
\newtheorem{conjecture}[theorem]{Conjecture}
\newtheorem{lemma}[theorem]{Lemma}
\newtheorem{corollary}[theorem]{Corollary}
\newtheorem{proposition}[theorem]{Proposition}
\numberwithin{equation}{section}
\newcommand{\term}[1]{{\color{termred}\bfseries\boldmath #1}}
\makeatletter
\renewcommand*\l@section{\@dottedtocline{1}{0em}{1.7em}}
\renewcommand*\l@subsection{\@dottedtocline{2}{1.7em}{2.05em}}
\newcommand{\frontcontents}{%
  \par\bigskip\noindent{\large\bfseries Contents}\par
  \begin{multicols}{2}\small\setlength{\parskip}{2.3pt}\@starttoc{toc}\end{multicols}}
\makeatother
\hypersetup{pdftitle={A Proof for Bondy's Cycle-Space Conjecture},
  pdfauthor={Han Hao, Xinmin Hou, Bo Ning, Shengjun Xu, Zhi Yin},
  pdfkeywords={cycle space, 3-connected graphs, long cycles, Bondy's cycle-space conjecture}}
\newtheorem{claim}{Claim}[theorem]
\renewcommand{\theclaim}{\arabic{claim}}

\newenvironment{claimproof}{%
  \begin{proof}[Proof of Claim~\theclaim]}{\end{proof}}
\newcommand{\Cyc}{\mathcal{C}(G)}
\newcommand{\Even}{\mathcal{C}_0}
\newcommand{\Odd}{\mathcal{C}_1}
\newcommand{\mail}[1]{\href{mailto:#1}{\texttt{#1}}}
\newcommand{\mainstatement}{Let $d\ge 3$ be an integer and let $G$ be a
3-connected graph on $n\ge 2d$ vertices with $\delta(G)\ge d$.
Then every cycle of $G$ can be written as a symmetric difference of cycles
of length at least $2d-1$, with the number of summands chosen to be either
even or odd.}

\newlist{partslist}{enumerate}{1}
\setlist[partslist]{label=(\arabic*),leftmargin=2.1em,itemsep=2pt,topsep=3pt,parsep=0pt}
\title{\vspace{-2em}A Proof for Bondy's Cycle-Space Conjecture}
\author{Han Hao\thanks{School of Mathematical Sciences, University of Science and Technology of China, Hefei, Anhui 230026, China. Email: \mail{polaris142857@mail.ustc.edu.cn}.}
\quad Xinmin Hou\thanks{School of Mathematical Sciences, University of Science and Technology of China, Hefei, Anhui 230026, China, and Hefei National Laboratory, University of Science and Technology of China, Hefei, Anhui 230088, China. Email: \mail{xmhou@ustc.edu.cn}.}
\quad Bo Ning\thanks{College of Computer Science, Nankai University, Tianjin 300350, China. Email: \mail{bo.ning@nankai.edu.cn}.}
\quad Shengjun Xu\thanks{School of Mathematical Sciences, University of Science and Technology of China, Hefei, Anhui 230026, China. Email: \mail{kno3qaq@mail.ustc.edu.cn}.}
\quad Zhi Yin\thanks{School of Mathematical Sciences, University of Science and Technology of China, Hefei, Anhui 230026, China. Email: \mail{yinzhi@mail.ustc.edu.cn}.}}
\date{December 30, 2026}

\begin{document}
\maketitle
\begin{abstract}
\indent In 1979, Bondy conjectured that in every finite simple 3-connected graph $G$ with
minimum degree $\delta(G)\ge d\ge 3$ and $v(G)\ge 2d$, every cycle can
be written as the symmetric difference of an odd number of cycles of length
at least $2d-1$. In this paper, we confirm this conjecture in the following
equivalent form: Every cycle of $G$ can be written as the symmetric
difference of both an even number and an odd number of cycles of length
at least $2d-1$.
\end{abstract}


\frontcontents
\begingroup
\renewcommand\thefootnote{}\begin{NoHyper}\footnotetext{The authors are listed in alphabetical order by surname.}\end{NoHyper}
\endgroup
\clearpage
\section{Introduction}\label{sec:intro}

All graphs considered in this paper are finite and simple. The \term{edge space}
$\mathcal{E}(G)$ of a graph $G$ consists of all subsets of $E(G)$, with
symmetric difference $\triangle$ as addition over $\mathrm{GF}(2)$.
The \term{cycle space} $\Cyc$ is the subspace generated by the edge sets of
the cycles of $G$. If $G$ is
connected and $T$ is a spanning tree of $G$, then the unique cycles in
$T+e$, one for each $e\in E(G)\setminus E(T)$, form a basis of $\Cyc$.
Indeed, to express a cycle in this basis, it suffices to take the sum of
the fundamental cycles corresponding to its edges outside $T$.

Which families of cycles generate the cycle space? Mac~Lane~\cite{MacLane}
characterized planar graphs as those having a cycle basis in which each
edge occurs at most twice. In a 3-connected plane graph, the boundaries
of all but one of the faces form such a basis. Tutte~\cite[(2.5)]{Tutte}
proved that in every 3-connected graph the induced cycles $C$ for which $G-V(C)$ is connected generate the cycle space.

One may also require all the cycles in a generating family to pass through
a prescribed set of vertices. Let $G$ be a $k$-connected graph and let
$S$ be a set of $k-1$ vertices of $G$, where $k\ge 2$. Bondy and
Lov\'asz~\cite{BL} proved that the cycles through $S$ generate the cycle
space of $G$. Moreover, if $k\ge 3$, every cycle of $G$ is the symmetric
difference of an \emph{odd} number of cycles through $S$. They~\cite{BL}  also
characterized the exceptions when $k$ vertices are prescribed.

We study generating families in which every cycle has at least a prescribed length. Recall that an old theorem due to Dirac~\cite{Dirac} states that every 2-connected
graph of order $n$ and minimum degree at least $d$ contains a cycle of
length at least $\min\{n,2d\}$. How long can we require the cycles in a
basis to be? Hartman~\cite{Hartman} proved that the cycles of length at
least $d+1$ generate the cycle space of every 2-connected graph of minimum
degree at least $d$, unless $d$ is odd and $G\cong K_{d+1}$. In~\cite{L2}, 
Locke gave a simpler proof.

The bound $d+1$ is best possible even when $n=2d$. Take two copies of
$K_{d+1}$ having precisely an edge $uv$ and its ends in common.
Their union is 2-connected and has minimum degree $d$. Every cycle
containing $uv$ lies in one of the two copies and hence has length at
most $d+1$. Thus no sum of cycles of length at least $d+2$ contains $uv$.

Our focus is the following conjecture which commonly was credited to Bondy. 
Hartman~\cite[Section~4]{Hartman} recorded Bondy's conjecture
without the parity requirement. Locke~\cite[Conjecture~1]{L92}
stated the following stronger version, citing a 1979 communication
from Bondy. 
Bondy later stated
it for $d=\delta(G)\le n/2$ in the \emph{Handbook of Combinatorics} 
(see \cite[Conjecture~4.14]{Bondy}).

\begin{conjecture}[Bondy]\label{con:bondy}
Let $d\ge 3$ be an integer and let $G$ be a 3-connected graph on $n\ge 2d$
vertices with $\delta(G)\ge d$. Then every cycle of $G$ can be written
as the symmetric difference of an odd number of cycles, each of length
at least $2d-1$.
\end{conjecture}

Voss and Zuluaga~\cite{VZ} proved that a 2-connected nonbipartite graph
of order $n$ and minimum degree $3\le\delta\le n/2$ contains an odd cycle of
length at least $2\delta-1$ and an even cycle of length at least $2\delta$.
As Bondy~\cite[pp.~39--40]{Bondy} pointed out, Conjecture~\ref{con:bondy}
would give both conclusions for 3-connected graphs. Indeed, set $d=\delta$
and apply the conjecture to an odd cycle. At least one summand is odd.
Now apply it to an even cycle, which exists since any three internally
disjoint paths with the same ends include two of the same parity. An odd
number of odd cycles cannot sum to an even cycle, so one summand is even
and has length at least $2d$.

Locke~\cite{L3} proved that cycles of length at least $2d-1$
generate $\Cyc$ if $G$ is non-Hamiltonian or $n\ge4d-5$.
For Hamiltonian graphs, Barovich and Locke~\cite[Theorem~2.2]{Barovich}
proved this for $n\le8$, $n\ge4d-7$ and some intermediate cases.
As Locke~\cite[p.~78]{L92} observed, adding an odd representation
of the empty set reverses the parity of the number of summands.
Conversely, summing the odd representations of the three cycles
of a theta graph gives one for the empty set. In the same paper~\cite{L92},
Locke also sketched the non-Hamiltonian case.
Locke and Teng~\cite{LT} obtained such a sum with all lengths
at least $2d$ if $G$ is non-Hamiltonian or bipartite.

We shall give some explanation why
this settles the non-Hamiltonian case. For bipartite $G$, we need
only verify generation when $G$ is Hamiltonian and $9\le n\le4d-8$.
Let $(X,Y)$ be a bipartition of $G$. If $S$ is a cut of three
vertices, then, since $d\ge5$, each component of $G-S$ meets both
parts and has at least
$(d-|S\cap X|)+(d-|S\cap Y|)=2d-3$ vertices.
This gives $n\ge4d-3$, a contradiction.
Thus $G-x$ is 3-connected for every vertex $x$ and is
non-Hamiltonian since it is bipartite of odd order.
Hence \cite[Theorem~2.2]{Barovich} applies.

At $n=2d$ the only permitted lengths are $n-1$ and $n$. For fixed $\varepsilon>0$ and sufficiently large $n$,
Heinig~\cite{Heinig} proved that
$\delta(G)\ge(1/2+\varepsilon)n$ ensures generation by
cycles of lengths $n-1$ and $n$ for even $n$, and by
Hamilton cycles for odd $n$. For odd $n$, Christoph, Nenadov
and Petrova~\cite[Theorem~1.1]{CNP} lowered the bound to $n/2+37$,
and Hou and Yin~\cite[Corollary~1.6]{HY} to $\delta(G)>n/2$.
Their result implies the conjecture for all sufficiently large $n$
with $\delta(G)>n/2$. For even $n$, apply it to each $G-x$,
since $\delta(G-x)\ge n/2>(n-1)/2$. Every non-spanning cycle is
then a sum of $(n-1)$-cycles, and every Hamilton cycle splits along
a chord. Thus in both cases odd cycles of length at least $2d-1$
generate $\Cyc$. By Dirac's theorem~\cite{Dirac}, $G$ contains an
even cycle of length $n$ or $n-1$. It is a sum of an even number
of these odd cycles. Adding it gives the required odd sum.

We prove Conjecture~\ref{con:bondy} in the following equivalent form.

\begin{theorem}[Main Theorem]\label{thm:main}
\mainstatement
\end{theorem}

The order and length bounds in Theorem~\ref{thm:main} are sharp. In $K_{2d}$,
every cycle of length at least $2d$ is even, so no sum of such cycles is
a triangle. In $K_{2d-1}$, every cycle of length at least $2d-1$ is odd,
so no odd sum of such cycles is a 4-cycle.

Throughout this paper, we say that a cycle is \term{long} if it has length at least
$2d-1$. For the given $G$ and $d$, let \term{$\Even$} (resp.\ \term{$\Odd$}) denote the family of edge
sets of $G$ that can be written as the symmetric difference of an even
(resp.\ odd) number of long cycles. We allow the empty sum and identify
each cycle with its edge set. Note that $\Even$ is a subspace of $\Cyc$.
Thus Theorem~\ref{thm:main} is equivalent to
$\Even=\Odd=\Cyc.$
For a cycle $C$ of $G$ and each $x\in V(G)\setminus V(C)$, write
$A(x):=N_G(x)\cap V(C)$. We reduce Theorem~\ref{thm:main} to the following
proposition.

\begin{proposition}\label{prop:main}
Let $G$ and $d$ be as in Theorem~\ref{thm:main}. Suppose that $C$ is a
chordless cycle of $G$ satisfying
\begin{equation}\tag{$*$}\label{star}
\begin{gathered}
 |A(x)|\le 3 \text{ for every } x\in V(G)\setminus V(C),\\
 \text{and whenever } |A(x)|=3,\text{ the three vertices of } A(x)
 \text{ are consecutive on }C.
\end{gathered}
\end{equation}
Then $C\in\Even$.
\end{proposition}

\begin{proof}[\bf{Proof of Theorem~\ref{thm:main} assuming Proposition~\ref{prop:main}}]
\leavevmode\par\nopagebreak
\indent\hypertarget{step:1}{We first show} that every cycle belongs to $\Even$. Suppose not, and choose a shortest
cycle $C\notin\Even$. Clearly, $C$ is chordless. Otherwise, a chord of $C$
splits it into two shorter cycles, both of which belong to $\Even$ by the
minimality of $C$. Since their symmetric difference is $C$, this is a
contradiction.

We claim that $C$ satisfies~\eqref{star}. Suppose that some
$x\in V(G)\setminus V(C)$ violates~\eqref{star}. Let $a_1,\ldots,a_k$ be
the vertices of $A(x)$ in cyclic order on $C$, with indices taken modulo $k$.
These vertices divide $C$ into $k$ segments, each of length at most $e(C)-3$.
Indeed, either $k\ge 4$, or $k=3$ and the three vertices are not consecutive
on $C$. In either case, each complementary segment has length at least three.

For each $i$, the segment $a_iCa_{i+1}$, together with the edges
$xa_i$ and $xa_{i+1}$, forms a cycle of length at most $e(C)-1$. By the
minimality of $C$, all these cycles belong to $\Even$. Their symmetric
difference is $C$, a contradiction.

Thus $C$ satisfies~\eqref{star}, and Proposition~\ref{prop:main} yields
$C\in\Even$, again a contradiction.

We next show that every cycle also belongs to $\Odd$. By Dirac's
theorem~\cite{Dirac}, $G$ contains a cycle $C'$ of length at least $2d$.
By the \hyperlink{step:1}{first part of the proof}, $\Even=\Cyc$. Hence, for every cycle $C$ of
$G$, we have $C\triangle C'\in\Even$. Since $C'$ is long,
$C=(C\triangle C')\triangle C'\in\Odd.$
This completes the proof.
\end{proof}

It remains to prove Proposition~\ref{prop:main}.

\section{Proof Sketch and Preliminaries}\label{sec:prelim}

\noindent\textbf{Notation.}
We follow Bondy and Murty~\cite{BM}. For a graph $G$, write $V(G)$ and $E(G)$
for its vertex and edge sets, and $v(G):=|V(G)|$ and $e(G):=|E(G)|$ for its
order and size. We put $n:=v(G)$. For $x\in V(G)$, let $N_G(x)$ and $d_G(x)$
denote its neighbour set and degree. For $X\subseteq V(G)$, put
$N_G(X):=\bigcup_{x\in X}N_G(x)$. Its external neighbours form the set
$N_G(X)\setminus X$. For $U\subseteq V(G)\setminus V(C)$, put
$A(U):=N_G(U)\cap V(C)=\bigcup_{x\in U}A(x).$
The length of a path $P$ is $e(P)$. We write $uPv$ for the segment of $P$
from $u$ to $v$. On a cycle $C$ with a specified cyclic order, $aCb$ denotes
the segment from $a$ to $b$ in that order, and $d_C(a,b)$ denotes their
distance in $C$. A \term{$C$-path} is a path of length at least two with
distinct ends on $C$ and all internal vertices outside $C$.

\subsection{Sketch of the proof}\label{sec:sketch}

We prove Proposition~\ref{prop:main} in three steps.
Let $C$ be a chordless cycle satisfying~\eqref{star} and suppose that
$C\notin\mathcal{C}_0$. Put $H=G-V(C)$. Since no two long cycles sum
to $C$, Lemma~\ref{l:2.1} gives
\[
    e(P)+d_C(a,b)\le 2d-2
    \qquad\text{and}\qquad
    e(P)+e(Q)\le 2d-4.
\]
The first bound holds for a $C$-path $P$ with ends $a,b$, and the
second for two disjoint $C$-paths $P,Q$ whose ends alternate on $C$.
For lower bounds we use the Erd\H{o}s--Gallai theorem on paths with
prescribed ends~\cite[p.~345, (1.16)]{EG}
(see also Bondy~\cite[Corollary~4.12]{Bondy} and
Lov\'asz~\cite[Problem~10.19]{Lovasz}).

\smallskip
\noindent\textbf{Step 1. Show that $H$ is connected}
(Lemma~\ref{l:3.1}).
Suppose otherwise. If $C$ is a triangle, paths through distinct
components of $H$ give $C\in\mathcal{C}_0$. For $v(C)\ge4$, we seek
two $C$-paths with alternating ends, one through each of two distinct
components and both of length at least $d-1$. Such paths violate
the second bound.
If no such pair exists, Lemma~\ref{l:3.3} yields a connected set with
exactly three external neighbours. We use paths through this set
to write $C$ as a sum of four long cycles.

\smallskip
\noindent\textbf{Step 2. Show that no $C$-path covers $H$}
(Lemma~\ref{l:4.1}).
If a $C$-path covers $H$, the first bound gives $v(H)\le 2d-4$.
Together with $n\ge 2d$ and $v(C)(d-2)\le 3v(H)$, this gives
$4\le v(C)\le 6$ and $v(H)\ge 2d-5$. We split a Hamilton path
of $H$ to obtain two disjoint $C$-paths with alternating ends
and total length $v(H)+2>2d-4$.

\smallskip
\noindent\textbf{Step 3. Reroute a longest $C$-path}
(Lemma~\ref{l:4.2}).
Let $P=sv_1\cdots v_pt$ be a longest $C$-path. By Step~2, we may
choose a component $H_1$ of $H[V(H)\setminus V(P)]$. We replace
the ends of $P$ by two auxiliary vertices and compare segments of
the resulting path with detours through $H_1$. Menger's theorem and
Lemma~\ref{l:2.2}(1) give lower bounds for the lengths of at least
two edge-disjoint segments. These bounds sum to at least $2d-4$,
while $e(P)\le 2d-3$. Hence at least one segment attains its bound.

Using Lemma~\ref{l:2.2}(2), which follows from a result of
Enomoto~\cite{Enomoto}, we show that $H_1$ is a clique.
Rerouting an end segment through $H_1$, we may assume that
$|A(v_p)|=3$. If $C$ is a triangle, we write it as a sum of three
triangles in $\mathcal{C}_0$. Otherwise, we show that $A(x)=A(v_p)$
for every $x\in V(H)\setminus V(P)$. For $q\in V(C)\setminus A(v_p)$,
counting predecessors along $P$ gives $|N_G(q)\cap V(H)|\le d-3$.
But $q$ has at least $d-2$ neighbours in $H$ since $C$ is chordless.

\setlength{\abovedisplayskip}{8pt plus 2pt minus 3pt}
\setlength{\belowdisplayskip}{8pt plus 2pt minus 3pt}
\setlength{\belowdisplayshortskip}{5pt plus 2pt minus 2pt}
\subsection{Preliminaries}\label{sec:lemmas}

Except in the statements of Lemma~\ref{l:2.2} and Theorem~\ref{thm:2.4},
let $G$ and $d$ be as in Theorem~\ref{thm:main}.
We first bound the lengths of $C$-paths in a counterexample
to Proposition~\ref{prop:main}.
Related decompositions appear in the proofs of Lemmas~1 and~3
and in Case~(ii) of the proof of Lemma~9 in Locke~\cite{L92}.

\begin{lemma}\label{l:2.1}
Let $C$ be a chordless cycle of $G$ satisfying~\eqref{star}. If
$C\notin\Even$, then the following hold.
\begin{partslist}
\item For every $C$-path $P$ with ends $a$ and $b$,
\[
    e(P)+d_C(a,b)\le 2d-2.
\]
\item If $P$ and $Q$ are vertex-disjoint $C$-paths whose ends alternate on $C$, then
\[
    e(P)+e(Q)\le 2d-4.
\]
\item Let $H$ be the induced subgraph $G-V(C)$. Then we have
\[
    v(C)(d-2)\le\sum_{x\in V(H)} |A(x)|\le 3v(H).
\]
\end{partslist}
\end{lemma}
\begin{proof}
Since $C\notin\Even$, whenever two cycles have symmetric difference $C$,
at least one of them has length at most $2d-2$.

(1) Each of the two $ab$-segments of $C$ forms a cycle with $P$. The two
cycles have symmetric difference $C$, and the smaller of their lengths is $e(P)+d_C(a,b)$.
This proves (1).

(2) Let $a,b,c,e$ be the ends of the two paths in cyclic order on $C$,
where $P$ joins $a$ to $c$ and $Q$ joins $b$ to $e$. Consider the four
segments $aCb$, $bCc$, $cCe$ and $eCa$ whose interiors contain
none of these four vertices. Then
$P\cup Q\cup aCb\cup cCe$ and
$P\cup Q\cup bCc\cup eCa$
are two cycles whose symmetric difference is $C$. Each has length at least
$e(P)+e(Q)+2$. Hence $e(P)+e(Q)+2\le 2d-2$, proving (2).

(3) Since $C$ is chordless, every vertex of $C$ has at least $d-2$
neighbours in $H$. By~\eqref{star}, every vertex of $H$ has at most three
neighbours on $C$. Counting the edges between $C$ and $H$ gives (3).
\end{proof}

We use the following standard results on long paths. Part~(1) of the following lemma is due to Erd\H{o}s and
Gallai~\cite[p.~345, (1.16)]{EG}, and part~(2) follows
from a result of Enomoto~\cite{Enomoto}, as stated by
Zhang, Li and Broersma~\cite[Theorem~B(2), p.~328]{ZLB}.
One can also see Fan~\cite[Theorem~1]{Fan}, who replaced the minimum degree
of the vertices other than $u$ and $v$ by their average
degree in $G$ and characterized equality.

\begin{lemma}\label{l:2.2}
Let $u$ and $v$ be distinct vertices of a 2-connected graph $G$. Suppose
that $p\ge 2$ is an integer and $d_G(x)\ge p$ for every
$x\in V(G)\setminus\{u,v\}$.
\begin{partslist}
\item There is a $uv$-path in $G$ of length at least $p$.
\item If $G-\{u,v\}$ is connected and a longest $uv$-path in $G$ has
length $p$, then $G-\{u,v\}\cong K_{p-1}$ and every vertex of this
clique is adjacent to both $u$ and $v$.
\end{partslist}
\end{lemma}

We will repeatedly use the following corollary to find long paths through
a connected set with exactly three external neighbours.

\begin{corollary}\label{l:2.3}
Let $X\subseteq V(G)$ be such that $G[X]$ is connected and
$|N_G(X)\setminus X|=3$. Let $s,t$ be distinct vertices of $N_G(X)\setminus X$.
\begin{partslist}
\item There is an $st$-path of length at least $d-1$ with all internal vertices in $X$.
\item If $|X|\ge d-1$, such a path can be chosen to have length at least $d$.
\item We have $|X|\ge d-2$. If equality holds, then $G[X]\cong K_{d-2}$
and every vertex of $X$ is adjacent to all three vertices of $N_G(X)\setminus X$.
\end{partslist}
\end{corollary}
\begin{proof}
Write $N_G(X)\setminus X=\{s,t,w\}$. Let $G_0$ be obtained from $G[X\cup\{s,t\}]$
by adding the edge $st$ if it is absent.

We claim that $G_0$ is 2-connected. Since $G[X]$ is connected and both $s$
and $t$ have neighbours in $X$, neither is a cut vertex of $G_0$. If some
$z\in X$ were a cut vertex, then $s$ and $t$ would lie in the same component
of $G_0-z$ since $st\in E(G_0)$. For the vertex set $Y$ of any other component,
we would have $N_G(Y)\setminus Y\subseteq\{z,w\}$, contrary to 3-connectivity.

For every $x\in X$, we have $N_G(x)\setminus V(G_0)\subseteq\{w\}$, so
$d_{G_0}(x)\ge d-1$. By Lemma~\ref{l:2.2}(1), a longest $st$-path $P$ in
$G_0$ has length at least $d-1$. This proves (1).

Since $G_0-\{s,t\}=G[X]$ is connected, Lemma~\ref{l:2.2}(2) implies that
$e(P)=d-1$ is possible only if $|X|=d-2$. Thus $e(P)\ge d$ whenever $|X|\ge d-1$,
proving (2).

Finally, for every $x\in X$,
$d\le d_G(x)\le (|X|-1)+3=|X|+2.$
Thus $|X|\ge d-2$. If equality holds, each $x\in X$ is adjacent to every
other vertex of $X$ and to all three vertices of $N_G(X)\setminus X$, proving (3).
\end{proof}

We also recall two forms of Menger's theorem~\cite{Diestel}.

\begin{theorem}[Menger's theorem]\label{thm:2.4}
Let $G$ be a graph.
\begin{partslist}
\item For $A,B\subseteq V(G)$, the minimum size of a vertex set meeting
every $(A,B)$-path in $G$ equals the maximum number of pairwise
vertex-disjoint $(A,B)$-paths in $G$. Each vertex of $A\cap B$ counts as
a path of length zero.
\item For $1\le k<v(G)$, the graph $G$ is $k$-connected if and only if
every two distinct vertices of $G$ are joined by $k$ internally vertex-disjoint paths.
\end{partslist}
\end{theorem}

We now turn to the proof of Proposition~\ref{prop:main}. Throughout
Sections~\ref{sec:disconnected} and~\ref{sec:connected}, let $G$ and $d$
be as in Theorem~\ref{thm:main} (so $d\ge 3$, $G$ is a 3-connected graph
on $n\ge 2d$ vertices, and $\delta(G)\ge d$), let $C$ be a chordless
cycle of $G$ satisfying~\eqref{star}, and set $h:=v(C)$ and $H:=G-V(C)$.
We first consider the case in which $H$ is disconnected
(Section~\ref{sec:disconnected}) and then the case in which $H$ is
connected (Section~\ref{sec:connected}).

\section{Non-Connected Case}\label{sec:disconnected}

We now consider Proposition~\ref{prop:main} when $H=G-V(C)$ is disconnected.

Let $G$ and $d$ be as in Theorem~\ref{thm:main}. In this case
Proposition~\ref{prop:main} takes the following form.

\begin{lemma}\label{l:3.1}
Suppose that $C$ is a chordless cycle of $G$ satisfying \eqref{star}.
If $H=G-V(C)$ is disconnected, then $C\in\Even$.
\end{lemma}

For each component $H_i$ of $H$, put $U_i:=V(H_i)$. By Menger's
theorem and the 3-connectivity of $G$, we have $|A(U_i)|\ge 3$.
A path through a set $U$ has all its internal vertices in $U$.

We first consider the case in which $C$ is a triangle.

\begin{lemma}\label{l:3.2}
Suppose $C=abca$ is a triangle, i.e.\ $h=3$. Then $C\in\Even$.
\end{lemma}

\begin{proof}
Since $|A(U_i)|\ge 3$, each component $H_i$ of $H$ is adjacent to all three vertices of $C$.

\medskip
\noindent\textbf{Case 1.} There is a component $H_1$ of $H$ with $v(H_1)\ge d-1$.

Since $H$ is disconnected, we may choose another component $H_2$.

By Corollary~\ref{l:2.3}, we can take an $ab$-path $P_{ab}$, a $bc$-path
$P_{bc}$ and a $ca$-path $P_{ca}$ through $U_1$, each of length at least $d$,
and an $ab$-path $Q_{ab}$, a $bc$-path $Q_{bc}$ and a $ca$-path $Q_{ca}$
through $U_2$, each of length at least $d-1$.

Therefore, the six cycles
$aP_{ab}bQ_{ab}a$, $bP_{bc}cQ_{bc}b$, $cP_{ca}aQ_{ca}c$, $aP_{ab}bcQ_{ca}a$, $bP_{bc}caQ_{ab}b$, and $cP_{ca}abQ_{bc}c$
are simple and each has length at least $2d-1$.

Each of the six paths occurs twice in these cycles, whereas each of the
edges $ab,bc,ca$ occurs once. Thus the symmetric difference of the six
cycles is $C=abca$, and hence $C\in\Even$.

\medskip
\noindent\textbf{Case 2.} Each component of $H$ has at most $d-2$ vertices.

By Corollary~\ref{l:2.3}, each component has $d-2$ vertices, and each
vertex of $H$ is adjacent to $a,b$ and $c$. Since
$2(d-2)+3=2d-1<2d\le v(G),$
$H$ has at least three components. Choose three of them, $H_1,H_2,H_3$,
and take any $x\in U_3$. In particular, $xa,xb,xc\in E(G)$.

Applying Corollary~\ref{l:2.3} again, we can take a $ca$-path $P_{ca}$
through $U_1$ and a $bc$-path $Q_{bc}$ through $U_2$, each of length at least $d-1$.

The two simple cycles
$abQ_{bc}cP_{ca}a$ and $axbQ_{bc}cP_{ca}a$
each have length at least $2(d-1)+1=2d-1$. Their symmetric difference
is the triangle $abxa$, so $abxa\in\Even$. Similarly, both $bcxb$ and
$caxc$ belong to $\Even$. Therefore
$C=abxa\triangle bcxb\triangle caxc\in\Even.$ \qedhere
\end{proof}

We next consider the case $h\ge 4$. For distinct $p,q\in V(C)$, the two open
segments of $C$ determined by $p,q$ are the vertex sets
$V(pCq)\setminus\{p,q\}$ and $V(qCp)\setminus\{p,q\}$.
We first need the following lemma.

\begin{lemma}\label{l:3.3}
Suppose that $C$ is a chordless cycle satisfying \eqref{star} and that $h\ge 4$.
Let $H_1$ be a component of $H$ and let $p,q\in V(C)$ be distinct.
If the two open segments $I_1,I_2$ of $C$ determined by $p,q$ are both
adjacent to $H_1$, then at least one of the following holds.

\begin{partslist}
\item There is a $C$-path through $U_1$ of length at least $d-1$ connecting $I_1$ and $I_2$.

\item There exist $x\in U_1$ and a component of $H_1-x$ with vertex set $X$
such that $N_G(X)\setminus X=\{p,q,x\}$. In this case, $H_1-X$ is connected
and adjacent to both $I_1$ and $I_2$, and there is a $C$-path through $X$
of length at least $d-1$ with ends $p,q$.
\end{partslist}
\end{lemma}

\begin{proof}
If $d=3$, choose any $(I_1,I_2)$-path through $U_1$. Its length is at
least $2=d-1$, so (1) holds.

Now suppose $d\ge 4$.

Add vertices $i,j$ and the edge $ij$ to $H_1$. Join $i$ to all vertices
of $U_1$ adjacent to $I_1$ and $j$ to all vertices of $U_1$ adjacent to
$I_2$. Denote the resulting graph by $G'$.

\medskip
\noindent\textbf{Case 1.} $G'$ has a cut vertex $x$.

In this case $x\in U_1$. Let $X$ be the vertex set of a component of $G'-x$
containing neither $i$ nor $j$. Then $N_G(X)\setminus X\subseteq\{x,p,q\}$.
By Menger's theorem and the 3-connectivity of $G$, $|N_G(X)\setminus X|\ge 3$,
so $N_G(X)\setminus X=\{x,p,q\}$. Every other component of $H_1-x$
is adjacent to $x$, so $H_1-X$ is connected. Since $X$ has no
neighbours in $I_1\cup I_2$, both segments are still adjacent to $H_1-X$.
Corollary~\ref{l:2.3} gives a $pq$-path through $X$ of length at least $d-1$.
Thus (2) holds.

\medskip
\noindent\textbf{Case 2.} $G'$ is 2-connected.

For every $u\in U_1$, we have $|A(u)|\le 3$ by~\eqref{star}.
Hence $|N_G(u)\cap U_1|\ge d-3$, which implies that $v(H_1)\ge d-2$.

If $|A(u)|=3$, then $u$ has a neighbour in $I_1$ or $I_2$ and is therefore
adjacent to $i$ or $j$. Thus $d_{G'}(u)\ge d-3+1=d-2$. If $|A(u)|<3$,
we again have $d_{G'}(u)\ge d-2$. Since $d-2\ge 4-2=2$, we may apply
Lemma~\ref{l:2.2} to $G'$ with ends $i$ and $j$ to obtain an $ij$-path
of length at least $d-2$. Since $v(H_1)\ge d-2$, we have
$H_1\not\cong K_{d-3}$, so we may choose the $ij$-path to have length
at least $d-2+1=d-1$. Replacing the end edges by edges to $I_1$ and $I_2$,
respectively, gives (1).
\end{proof}

\Needspace{6\baselineskip}
\begin{lemma}\label{l:3.4}
Suppose $h\ge 4$. Then $C\in\Even$.
\end{lemma}

\begin{proof}
\leavevmode
\begin{claim}\label{cl:3.4.1}
There are distinct components $H_1,H_2$ of $H$ and vertices
$a,c\in A(U_1)$ and $b,e\in A(U_2)$ such that $a,b,c,e$ occur in this
cyclic order on $C$.
\end{claim}

\begin{claimproof}
The first claim also follows from Bruhn's proof of
Lemma~14~\cite[pp.~243--244]{Bruhn}.
We include a direct proof.

Suppose first that $A(U_1)=V(C)$ for some component $H_1$ of $H$.
Choose another component $H_2$. Since $|A(U_2)|\ge 3$ and $h\ge 4$, we
may choose $b,e\in A(U_2)$ that are nonadjacent on $C$. Choose $a$ and
$c$, one from each of the two open segments determined by $b$ and $e$.

Otherwise, choose $a,c\in A(U_1)$ so that the two open segments of $C$
determined by $a$ and $c$ are nonempty and one of them is disjoint from
$A(U_1)$. Since $G-\{a,c\}$ is connected and $C$ is chordless, some
component $H_2$ of $H$ is adjacent to both open segments. Thus $H_2\ne H_1$,
and we can choose $b,e\in A(U_2)$ so that $a,b,c,e$ occur in this cyclic
order on $C$.
\end{claimproof}

\begin{claim}\label{cl:3.4.2}
After interchanging $H_1$ and $H_2$ if necessary, we can choose a $C$-path
$P$ through $U_2$ of length at least $d-1$ such that $H_1$ is adjacent
to both open segments of $C$ determined by the ends of $P$.
\end{claim}

\begin{claimproof}
Apply Lemma~\ref{l:3.3} to $H_2$ and the two open segments determined by $a$ and $c$.

If (1) holds, let $P$ be the path given by (1).

Otherwise (2) holds, so $a,c\in A(U_2)$. Apply Lemma~\ref{l:3.3} to
$H_1$ and the open segments determined by $b,e$. In (1) the resulting
path has ends alternating with $b,e\in A(U_2)$. In (2) the path has
ends $b,e$, which alternate with $a,c\in A(U_2)$. In either case
interchange $H_1,H_2$ and take this path as $P$.
\end{claimproof}

Let $p,q$ be the ends of the path $P$ in Claim~\ref{cl:3.4.2}.
Apply Lemma~\ref{l:3.3} to $H_1$ and the vertices $p,q$.

If (1) holds, the resulting $C$-path $Q$ through $U_1$ is disjoint
from $P$ and their ends alternate on $C$. As $e(P)+e(Q)\ge 2d-2>2d-4$,
Lemma~\ref{l:2.1}(2) implies $C\in\Even$.

We may therefore assume that (2) holds. Choose $x\in U_1$ and $X\subseteq U_1\setminus\{x\}$
as in the lemma, with $N_G(X)\setminus X=\{p,q,x\}$. By Corollary~\ref{l:2.3},
we can choose a $px$-path $R_p$ and a $qx$-path $R_q$ through $X$, each
of length at least $d-1$. Since $H_1-X$ is adjacent to both open segments,
choose
$r$ on one segment and $s$ on the other so that we can find an $xr$-path
$B_r$ and an $xs$-path $B_s$ through $U_1\setminus X$.
Denote by $C_{sp}$ and $C_{rp}$
the $sp$- and $rp$-segments of $C$ avoiding $q$, and by $C_{sq}$ and $C_{rq}$
the $sq$- and $rq$-segments avoiding $p$. Consider the four cycles
$pPqR_qxB_rrC_{rp}p$,  $pPqR_qxB_ssC_{sp}p$, 
$qPpR_pxB_rrC_{rq}q$, and $qPpR_pxB_ssC_{sq}q.$
All four cycles are simple and have length at least $2d-1$. Among them,
$P$ occurs four times, each of $R_p,R_q,B_s,B_r$ occurs twice, and
each of $C_{rp},C_{rq},C_{sp},C_{sq}$ occurs once. Since
$C=pC_{rp}rC_{rq}qC_{sq}sC_{sp}p$, the symmetric difference of the
four cycles is $C$. Hence $C\in\Even$.
\end{proof}

Together, the cases $h=3$ and $h\ge 4$ prove Lemma~\ref{l:3.1} and settle the disconnected case.

\section{Connected Case}\label{sec:connected}
We now turn to the remaining case of Proposition~\ref{prop:main}, in which $H=G-V(C)$ is connected.
Throughout this section, let $G$ be as in Theorem~\ref{thm:main} and let $C$ be a chordless cycle satisfying~\eqref{star}.
Since $C$ is chordless, every vertex of $C$ has at least $d-2$ neighbours in $H$. We say that a $C$-path \term{covers} $H$ if its internal vertices are precisely the vertices of $H$.

\Needspace{7\baselineskip}
\begin{lemma}\label{l:4.1}
If there exists a $C$-path covering $H$, then $C\in\Even$.
\end{lemma}

\begin{proof}
Suppose, to the contrary, that $C\notin\Even$. Then Lemma~\ref{l:2.1}
applies. Let $p:=v(H)$. Since some $C$-path covers $H$, the graph $H$
has a Hamilton path, and Lemma~\ref{l:2.1}(1) gives $p\le 2d-4$. As
$n=h+p\ge 2d$, it follows from part (3) of the same lemma that
\[
  2d-h\le p\le 2d-4,\qquad h(d-2)\le 3p\le 6(d-2).
\]
Thus $4\le h\le 6$. If $h=4$ or $h=6$, then $p=2d-4$. Hence we only need to consider two cases.

\noindent\textbf{Case 1.} $p=2d-4$.

We first note that if $p\ge 3$ and $x_1\cdots x_p$ is a Hamilton path of $H$ with $d_H(x_1)+d_H(x_p)\ge p$, then $H$ has a Hamilton cycle.

Let $x,y$ be the two endvertices of any Hamilton path of $H$. We claim that
\begin{equation}\label{eq:4.1}
  d_C(a,b)\le 1,\qquad \forall a\in A(x),\,b\in A(y).
\end{equation}
Otherwise, adding $ax$ and $by$ to this path gives a $C$-path of length $2d-3$, contrary to Lemma~\ref{l:2.1}(1). Moreover, if $|A(x)|=3$, then the three vertices in $A(x)$ are consecutive on $C$, and only the middle one can belong to $A(y)$. The same holds with $x,y$ interchanged. Thus
\begin{equation}\label{eq:4.2}
  |A(x)|+|A(y)|\le 4.
\end{equation}
It follows that $d_H(x)+d_H(y)\ge 2d-4=p$.

If $p\ge 3$, let $w_1\cdots w_p w_1$ be a Hamilton cycle of $H$. Deleting any edge of this cycle gives a Hamilton path of $H$. Summing~\eqref{eq:4.2} over all edges of the cycle, we get
\[
 h(d-2)\le \sum_{x\in V(H)}|A(x)|\le 2p=4(d-2).
\]
If $p=2$, write $H=w_1w_2$. The same inequality follows directly
from~\eqref{eq:4.2}. Since $h\in\{4,5,6\}$, we have $v(C)=h=4$, and
equality holds in~\eqref{eq:4.2} for each pair of consecutive vertices.
Write $C=abcea$.

\setcounter{claim}{0}
\begin{claim}\label{cl:4.1.1}
We may label the vertices of $C$ so that
\[
 A(w_i)=
 \begin{cases}
 \{a,c\}, & \text{if $i$ is odd},\\
 \{b,e\}, & \text{if $i$ is even},
 \end{cases}
 \qquad 1\le i\le p.
\]
\end{claim}

\begin{claimproof}
For $x\in V(C)$, denote by $\bar{x}$ the vertex opposite to $x$ on $C$. Since $d_C(x,\bar{x})=2$, it follows from~\eqref{eq:4.1} that $x\in A(w_i)$ implies $\bar{x}\notin A(w_{i+1})$. Equality in~\eqref{eq:4.2} now gives
\[
 A(w_{i+1})=V(C)\setminus \{\bar{x}:x\in A(w_i)\},\qquad 1\le i<p.
\]
Applying this twice, we get $A(w_{i+2})=A(w_i)$ for $1\le i\le p-2$. Since every vertex of $C$ has a neighbour in $H$, $A(w_1)\cup A(w_2)=V(C)$. By~\eqref{eq:4.2}, the two sets are disjoint. Hence opposite vertices of $C$ belong to the same set.

By~\eqref{star}, each set has at most three vertices, so each consists of a pair of opposite vertices. Relabelling $C$ so that $a\in A(w_1)$ gives the claim.
\end{claimproof}

Since $p$ is even, Claim~\ref{cl:4.1.1} implies that the two disjoint $C$-paths
$a\,w_1\,c$ and $b\,w_2\cdots w_p\,e$
have alternating endvertices on $C$ and total length $p+2=2d-2$, contrary to Lemma~\ref{l:2.1}(2).

\Needspace{4\baselineskip}
\noindent\textbf{Case 2.} $h=5$ and $p=2d-5$.

Let $P=s\,v_1\cdots v_p\,t$ be a $C$-path covering $H$ and let $X=A(v_1)$ and $Y=A(v_p)$. Reversing $P$ if necessary, we may assume that $|X|\le |Y|$.

For each $b\in Y$, the two vertices at distance two from $b$ on the $5$-cycle $C$ are the ends of an edge $xy$ of $C$. Thus distinct vertices of $Y$ give distinct edges of $C$.

Since $1\le |X|\le 3$, $C[X]$ is a forest with at most $|X|-1<|Y|$ edges. Hence at least one of these $|Y|$ edges has an endvertex $e$ outside $X$. For the corresponding vertex $b\in Y$, we have $d_C(b,e)=2$.

If $|X|=1$, then $X=\{s\}$ and such an $e$ exists for every $b\in Y$, so we may take $b=t\ne s$. Thus we can always choose $a\in X\setminus \{b\}$. Take an internal vertex $c$ of the $be$-segment of $C$ not containing $a$.

Let
\[
 I_1=\{j:1\le j<p,\ cv_j\in E(G)\},\qquad
 I_2=\{j:1\le j<p,\ ev_{j+1}\in E(G)\}.
\]
We have $|I_1|\ge d-3$ since only $v_p$ can be omitted from the count of neighbours of $c$ in $H$, and $|I_2|\ge d-2$ since $e\notin A(v_1)$. Thus $|I_1|+|I_2|\ge 2d-5=p>p-1$. Choose $j\in I_1\cap I_2$. Then the two disjoint $C$-paths
$a\,v_1\cdots v_j\,c$ and $b\,v_p\cdots v_{j+1}\,e$
have alternating endvertices on $C$ and total length $p+2=2d-3$, contrary to Lemma~\ref{l:2.1}(2).
\end{proof}

It remains to consider the case in which no $C$-path covers $H$.
In this case every longest $C$-path has fewer than $v(H)$ internal vertices.

\begin{lemma}\label{l:4.2}
If no $C$-path covers $H$, then $C\in\Even$.
\end{lemma}

Suppose, to the contrary, that $C\notin\Even$. We first establish
several auxiliary lemmas.

Let $P=sv_1\cdots v_pt$ be a longest $C$-path and put $\ell:=e(P)=p+1$. Note that $p<v(H)$. By Lemma~\ref{l:2.1}(1),
$\ell\le 2d-2-1=2d-3.$

Add two vertices $\alpha,\beta$ to $H$ and join them to vertices of $H$
as follows.

For each $x\in V(H)$, add the edge $x\alpha$ if there exist
$u_1\in A(x)$ and $u_2\in A(v_p)$ with $u_1\ne u_2$. Add the edge
$x\beta$ if there exist $u_1\in A(x)$ and $u_2\in A(v_1)$ with $u_1\ne u_2$.

Denote the resulting graph by $G'$. Since $s\ne t$, $s\in A(v_1)$
and $t\in A(v_p)$, we have $v_1\alpha,v_p\beta\in E(G')$.

Let $P'=\alpha v_1Pv_p\beta$ be the path in $G'$ obtained by replacing $sv_1$ and $v_pt$ by $\alpha v_1$ and $v_p\beta$, respectively.

\begin{lemma}\label{l:4.3}
No proper subpath of $P'$ can be replaced by a path in $G'$ to obtain
a longer simple $\alpha\beta$-path.
\end{lemma}

\begin{proof}
Suppose that such a replacement is possible. If neither $\alpha v_1$
nor $v_p\beta$ is replaced, we obtain a $C$-path with ends $s,t$ that
is longer than $P$, contrary to the choice of $P$.

Suppose that $\alpha v_1$ is replaced and that the new path begins
with $\alpha x_1$. Since the replaced subpath is proper, the last edge
is still $v_p\beta$. By the definition of $\alpha x_1$, we can choose
$s'\in A(x_1)$ and $t'\in A(v_p)$ with $s'\ne t'$. Replacing $\alpha$
and $\beta$ by $s'$ and $t'$, respectively, gives a longer $C$-path,
a contradiction. The case in which $v_p\beta$ is replaced is symmetric.
\end{proof}

\begin{lemma}\label{l:4.4}
For every $x\in V(H)$, we have $d_{G'}(x)\ge d-1$. If equality holds,
then $|A(x)|=3$.
\end{lemma}

\begin{proof}
Since $C$ satisfies~\eqref{star}, $|A(x)|\le 3$.

If $|A(x)|\ge 2$, then $A(x)$ contains a vertex distinct from $s$ and
a vertex distinct from $t$. Hence $x\alpha,x\beta\in E(G')$. It follows
that $d_{G'}(x)=d_G(x)-|A(x)|+2\ge d-1$. If $d_{G'}(x)=d-1$, then
$d_G(x)=d$ and $|A(x)|=3$.

If $|A(x)|=1$, then at least one of $x\alpha$ and $x\beta$ belongs to
$E(G')$, so $d_{G'}(x)\ge d_G(x)-|A(x)|+1\ge d>d-1$. If $|A(x)|=0$,
then $d_{G'}(x)=d_G(x)\ge d>d-1$. Thus $d_{G'}(x)\ne d-1$ in either case.
\end{proof}

\Needspace{5\baselineskip}
\begin{lemma}\label{l:4.5}
For every nonempty $U\subseteq V(G')\setminus V(P')=V(H)\setminus V(P)$,
we have $|N_{G'}(U)\setminus U|\ge 3$.
\end{lemma}

\begin{proof}
Since $G$ is 3-connected, $|N_G(U)\setminus U|\ge 3$.

If $|A(U)|\ge 2$, then $A(U)$ contains a vertex distinct from $s$ and
a vertex distinct from $t$. Thus $\alpha,\beta\in N_{G'}(U)\setminus U$.
Since $H$ is connected, there is a vertex in
$(V(H)\setminus U)\cap N_G(U)\subseteq N_{G'}(U)\setminus U$.
Together with $\alpha,\beta$, this gives three distinct vertices in
$N_{G'}(U)\setminus U$.

If $|A(U)|=1$, the unique vertex of $A(U)$ differs from at least one
of $s$ and $t$. Hence at least one of $\alpha$ and $\beta$ belongs to
$N_{G'}(U)\setminus U$. It follows that
$|N_{G'}(U)\setminus U|\ge|N_G(U)\setminus U|-|A(U)|+1\ge 3$.

If $|A(U)|=0$, then $N_G(U)\subseteq V(H)$ and thus $N_G(U)\subseteq N_{G'}(U)$.
Therefore $|N_{G'}(U)\setminus U|\ge 3$.
\end{proof}

For a related bound on locally longest cycles through a
prescribed edge, see Fan~\cite[Theorem~4]{Fan}.
For the cycle $P'+\alpha\beta$ in $G'+\alpha\beta$,
Fan's hypothesis would also exclude a longer
$\alpha\beta$-path with all internal vertices in a single
component of $G'-V(P')$.
Lemma~\ref{l:4.3} concerns only proper subpaths of $P'$.
\begin{lemma}\label{l:4.6}
$2d-4\le \ell\le 2d-3$.
\end{lemma}

\begin{proof}
Fix a component $H_1$ of $G'-V(P')=H[V(H)\setminus V(P)]$.
Choose a nonempty $X\subseteq V(H_1)$ such that $|N_{G'}(X)\setminus X|$
is as small as possible. If there is more than one choice, take an inclusion-minimal one.
Put $S:=N_{G'}(X)\setminus X$. By Lemma~\ref{l:4.5}, $|S|\ge 3$.

The subgraph $G'[X]$ is connected. Otherwise the vertex set $X'$ of any
component of $G'[X]$ satisfies $N_{G'}(X')\setminus X'\subseteq S$,
contrary to the choice of $X$.

\setcounter{claim}{0}
\begin{claim}\label{cl:4.6.1}
In $G'-X$ there are $|S|$ pairwise vertex-disjoint $(S,V(P'))$-paths.
\end{claim}

\begin{claimproof}
Otherwise, by Theorem~\ref{thm:2.4}(1) applied in $G'-X$, some set
$T\subseteq V(G')\setminus X$ of size less than $|S|$ meets all such
paths. Let $H_2$ be the component of $G'-T$ containing $X$.
If $H_2$ meets $P'$, take a shortest path in $H_2$ from $X$ to $V(P')$.
Deleting its first vertex leaves a path in $G'-X$ from $S$ to
$V(P')$ avoiding $T$. Its subpath from the last vertex of $S$ to $V(P')$
is an $(S,V(P'))$-path, possibly trivial. This is a contradiction.
Thus $V(H_2)\subseteq V(H_1)$. As $N_{G'}(V(H_2))\setminus V(H_2)\subseteq T$,
this contradicts the minimality of $|S|$.
\end{claimproof}

By Claim~\ref{cl:4.6.1}, take such paths $R_1,\ldots,R_{|S|}$ with
ends $u_i\in S$ and $z_i\in V(P')$, labelled in the order of the $z_i$
on $P'$. Truncating if necessary, we may assume that each $R_i$ meets $P'$
only at $z_i$ and $S$ only at $u_i$.
In particular, if $u_i\in V(P')$, then $R_i$ is the trivial path at $u_i$.

\begin{claim}\label{cl:4.6.2}
$|S|\le d-1$.
\end{claim}

\begin{claimproof}
Note that each $z_i P'z_{i+1}$ is a proper subpath of $P'$.

For $1\le i<|S|$, join $u_i$ to $u_{i+1}$ by a path with at least one
internal vertex and all internal vertices in $X$. Such a path exists since
both ends have neighbours in $X$ and $G'[X]$ is connected. Together with
$R_i$ and $R_{i+1}$ it forms a path $Q_i$ meeting $P'$ only at $z_i,z_{i+1}$.
By Lemma~\ref{l:4.3}, $2\le e(Q_i)\le e(z_iP'z_{i+1})$. Thus
\[
 2(|S|-1)\le \sum_{i=1}^{|S|-1}e(Q_i)\le\sum_{i=1}^{|S|-1}e(z_iP'z_{i+1})\le e(P')=\ell\le 2d-3.
\]
Hence $|S|\le d-1$. In particular, $d\ge 4$ since $|S|\ge 3$.
\end{claimproof}

For any two distinct vertices $u,v\in S$, let $G_0:=G'[X\cup\{u,v\}]+uv$,
where $uv$ is added only if it is absent. We verify the hypotheses of
Lemma~\ref{l:2.2} for $G_0$.

First we show that $G_0$ is 2-connected. Otherwise $G_0$ has a cut
vertex $w$. Since $G'[X]$ is connected and $uv\in E(G_0)$, we have
$w\in X$. Let $Y$ be the vertex set of a component of $G_0-w$ containing
neither $u$ nor $v$. In this case
$N_{G'}(Y)\setminus Y\subseteq(S\cup\{w\})\setminus\{u,v\}$, so
$|N_{G'}(Y)\setminus Y|\le |S|+1-2=|S|-1$, contrary to the choice of $X$.

We next bound the degrees of the vertices in $X$. In passing from $G'$
to $G_0$, each $x\in X=V(G_0)\setminus\{u,v\}$ loses at most $|S|-2$
neighbours, all in $S\setminus\{u,v\}$. By Lemma~\ref{l:4.4},
\[
 d_{G_0}(x)\ge d_{G'}(x)-(|S|-2)\ge (d-1)-(|S|-2)=d-|S|+1.
\]
By Claim~\ref{cl:4.6.2}, $d-|S|+1\ge 2$.

For $1\le i<|S|$, take $u=u_i$ and $v=u_{i+1}$. Let $m_i$ be the length
of a longest $uv$-path in $G_0$. By Lemma~\ref{l:2.2}, $m_i\ge d-|S|+1\ge 2$,
so this path avoids the edge $uv$. Using it in $Q_i$ as in Claim~\ref{cl:4.6.2},
we obtain
\begin{equation}\label{eq:detour}
  e(z_iP'z_{i+1})\ge e(R_i)+m_i+e(R_{i+1})\ge d-|S|+1.
\end{equation}
Summing over $i$, we obtain
\begin{align*}
 \ell &\ge \sum_{i=1}^{|S|-1}e(z_iP'z_{i+1})\ge (d-|S|+1)(|S|-1)=2d-4+(d-1-|S|)(|S|-3)\ge 2d-4.
\end{align*}
\end{proof}

\begin{lemma}\label{l:4.7}
We use the notation from the proof of Lemma~\ref{l:4.6}.

For each component $H_1$ of $H[V(H)\setminus V(P)]=G'-V(P')$, the following hold.

\begin{partslist}
\item $|N_{G'}(V(H_1))\setminus V(H_1)|=|S|$.

\item $H_1\cong K_{d-|S|}$, $S=N_{G'}(V(H_1))\setminus V(H_1)$,
and each vertex in $V(H_1)$ is adjacent to every vertex of $S$.

\item $S\subseteq V(P')$. Moreover, $\alpha,\beta\in S$ and $\alpha=z_1,\beta=z_{|S|}$.

\item For every $x\in V(H_1)$, we have $|A(x)|=3$ and hence
$x\alpha,x\beta\in E(G')$.
\end{partslist}
\end{lemma}

\begin{proof}
If every segment in~\eqref{eq:detour} had length at least $d-|S|+2$, then
\[
 \ell\ge (|S|-1)(d-|S|+2)\ge 2d-4+(|S|-1)\ge 2d-2,
\]
contrary to Lemma~\ref{l:4.6}. Thus some segment has length $d-|S|+1$.
For this $i$, we have $m_i=d-|S|+1$ and $e(R_i)=e(R_{i+1})=0$.
Since $G_0-\{u_i,u_{i+1}\}=G'[X]$ is connected, Lemma~\ref{l:2.2}(2)
implies that $G'[X]$ is a clique of order $d-|S|$.

Each $x\in X$ has $d-|S|-1$ neighbours in $X$ and at most $|S|$ others
in $G'$, all in $S$. Thus $d_{G'}(x)\le d-|S|-1+|S|\le d-1$. By
Lemma~\ref{l:4.4}, $d_{G'}(x)=d-1$, so $x$ is adjacent to all of $S$
and $|A(x)|=3$. Hence $x\alpha,x\beta\in E(G')$. In particular,
$\alpha,\beta\in S$, so $\alpha=z_1$ and $\beta=z_{|S|}$.

We next show that $S\subseteq V(P')$. Suppose otherwise and choose
$y\in S\setminus V(P')$. Let $u_j=y$. Then $e(R_j)\ge 1$, and
$1<j<|S|$ since $\alpha,\beta\in S$. By~\eqref{eq:detour}, both segments
incident with $z_j$ have length at least $d-|S|+2$. Thus
\[
 \ell\ge (d-|S|+1)(|S|-1)+2\ge 2d-2,
\]
contrary to Lemma~\ref{l:4.6}.

Since $H_1$ is a component, there must be an edge from $V(H_1)\setminus X$
to $X$ in $G'$ if $V(H_1)\ne X$, contradicting the fact that
$N_{G'}(X)\setminus X=S\subseteq V(P')$. Thus $V(H_1)=X$.
\end{proof}

\begin{lemma}\label{l:4.8}
We may choose a longest $C$-path $P=sv_1\cdots v_pt$ such that
$|A(v_p)|=3$. If $\ell=2d-4$, we may also require that $|A(v_1)|=3$.
\end{lemma}

\begin{proof}
Fix any longest $C$-path $P$ and any component $H_1$ of $H[V(H)\setminus V(P)]$,
with $S$ as in Lemma~\ref{l:4.7}. Put $k=|S|$ and $b=d-k+1\ge 2$.
Since $z_1=\alpha$ and $z_k=\beta$, the $k-1$ segments in~\eqref{eq:detour}
partition $P'$. Each has length at least $b$, and
\[
  2d-4\le (k-1)b\le\ell\le 2d-3.
\]
Thus at least one of $\alpha P'z_2$ and $z_{k-1}P'\beta$ has length $b$.
If $\ell=2d-4$, both do.

Suppose the last segment has length $b$. For any prescribed $x\in V(H_1)$,
replace this segment by a path from $z_{k-1}$ through all $b-1$ vertices
of the clique $H_1$, ending with $x\beta$. This is possible by
Lemma~\ref{l:4.7}(2)--(4). Retain $s$ and choose the other end in
$A(x)\setminus\{s\}$. We obtain a longest $C$-path with first and last
internal vertices $v_1,x$, respectively. The old vertex $v_p$ is outside
this path, since $b\ge 2$. Applying Lemma~\ref{l:4.7}(4) to the new
longest path, with its own auxiliary graph, gives $|A(v_p)|=3$.

The same argument at the first segment gives $|A(v_1)|=3$ when that
segment has length $b$. Thus we may orient $P$ as required. If
$\ell=2d-4$, applying the two arguments separately to the original
path gives both conclusions for that path.
\end{proof}

We now return to the proof of Lemma~\ref{l:4.2}, under the assumption that $C\notin\Even$.

\begin{proof}
\textbf{Case 1.} $C$ is a triangle $abca$.

Choose $P$ as in Lemma~\ref{l:4.8}. By Lemma~\ref{l:4.7}, every vertex
in $V(H)\setminus V(P)$ is adjacent to all three vertices of $C$.
Relabelling if necessary, write $P=av_1\cdots v_pb$ and put $P_{ab}=P$.

\noindent\textbf{Case 1.1.} $\ell=2d-3$.

By Lemma~\ref{l:4.8}, we may replace the edge $v_pb$ of $P$ by $v_pc$
to obtain a $C$-path $P_{ac}$ from $a$ to $c$. Choose $x\in V(H)\setminus V(P)$.
Consider the five cycles
$aP_{ab}bca,$ $aP_{ab}bcxa$, $aP_{ab}bxca$, 
$aP_{ac}cba$, and $aP_{ac}cbxa.$
Each has length at least $2d-1$. The identities
$acxa=aP_{ab}bca\triangle aP_{ab}bcxa$,
$bcxb=aP_{ab}bca\triangle aP_{ab}bxca$, and
$abxa=aP_{ac}cba\triangle aP_{ac}cbxa$
show that all three triangles belong to $\Even$. Hence
$C=abca=acxa\triangle bcxb\triangle abxa\in\Even,$
a contradiction.

\noindent\textbf{Case 1.2.} $\ell=2d-4$.

Since $|V(H)\setminus V(P)|=n-(\ell+1+h-2)\ge 2$, we may choose distinct
vertices $x,y\in V(H)\setminus V(P)$. By Lemma~\ref{l:4.8}, replacing
$av_1$ in $P$ gives a $C$-path $P_{bc}$ with ends $b,c$, and replacing
$v_pb$ in $P$ gives a $C$-path $P_{ac}$ with ends $a,c$. Both paths have
length $2d-4$. The two cycles
$aP_{ab}bcxa$ and $aP_{ab}bycxa$
have length at least $2d-1$, so
$bcyb=aP_{ab}bcxa\triangle aP_{ab}bycxa\in\Even$.
Using the same $x,y$ and traversing $P_{bc}$ from $b$ to $c$ and $P_{ac}$
from $c$ to $a$, we likewise obtain
$acya=bP_{bc}caxb\triangle bP_{bc}cyaxb\in\Even,$
$abya=cP_{ac}abxc\triangle cP_{ac}aybxc\in\Even.$
Hence, we have
$C=abca=bcyb\triangle abya\triangle acya\in\Even,$
a contradiction.

\noindent\textbf{Case 2.} $h\ge 4$.

Write $C=a_1\cdots a_ha_1$, with subscripts taken modulo $h$, and let
$T_i:=\{a_{i-1},a_i,a_{i+1}\}$ be the set of three consecutive vertices on $C$
centred at $a_i$. By Lemma~\ref{l:4.8} and~\eqref{star}, we may suppose
$A(v_p)=T_i$.

\setcounter{claim}{0}
\begin{claim}\label{cl:4.2.1}
For every $x\in V(H)\setminus V(P)$, we have $A(x)=T_i=A(v_p)$.
Moreover, $|A(v_1)|=1$ if $\ell=2d-3$, and $|A(v_1)|=3$ if $\ell=2d-4$.
\end{claim}

\begin{claimproof}
Suppose first that $\ell=2d-3$. By Lemma~\ref{l:2.1}(1), every vertex
of $A(v_1)$ is at distance at most one on $C$ from every vertex of
$A(v_p)$. Thus $A(v_1)=\{a_i\}$. Fix $x\in V(H)\setminus V(P)$
and consider its component in $H[V(H)\setminus V(P)]$. In the proof of Lemma~\ref{l:4.8}
the first segment cannot have length $d-|S|+1$, for otherwise
$|A(v_1)|=3$. Hence the last segment has this length. We may therefore
keep $v_1$ and make $x$ the last internal vertex. For every
$w\in A(x)\setminus\{a_i\}$ this gives a longest $C$-path with ends
$a_i,w$, so $d_C(a_i,w)\le 1$. Since $|A(x)|=3$ by Lemma~\ref{l:4.7},
we have $A(x)=T_i$.

\Needspace{10\baselineskip}
Now let $\ell=2d-4$ and fix $x\in V(H)\setminus V(P)$.
Both end segments for its component attain the lower bound. Keeping $P$
or replacing just one end segment as in Lemma~\ref{l:4.8}, we can use
any two of $x,v_1,v_p$ as the first and last internal vertices of a
longest $C$-path, leaving the third outside. All three have three neighbours
on $C$.

If $h\ge 6$, pair $x$ with $v_p$. Any two distinct vertices
$u\in A(x)$ and $w\in A(v_p)$ can serve as the ends of this path.
By Lemma~\ref{l:2.1}(1), $d_C(u,w)\le 2$. Since
$\{u\in V(C):d_C(u,w)\le 2\text{ for every }w\in T_i\}=T_i$,
we obtain $A(x)=T_i$.

For $h=4$ or $5$, each $T_j$ is determined by its centre $a_j$.
Write $A(v_1)=T_{j_1}$, $A(v_p)=T_{j_2}$ and $A(x)=T_{j_3}$.
We may assume that these sets are not all equal.

Choose $T_j$ so that one of the other two sets contains $a_j$ and the
other contains some $r\notin T_j$. If two sets coincide, choose one of
these as $T_j$. Otherwise the three centres are distinct. Since $h=4$
or $5$, two centres are adjacent on $C$, say $a_{j_1}$ and $a_{j_2}$.
Take $T_j=T_{j_1}$. Then $T_{j_2}$ contains $a_{j_1}$ and $T_{j_3}$
contains some $r\notin T_{j_1}$.

Let $y$ be the vertex corresponding to the chosen occurrence of $T_j$ and call the other
two vertices $u,v$ so that $a_j\in A(u)$ and $r\in A(v)$. Take a longest
$C$-path $Q$ with first and last internal vertices $u,v$ and with $y$
outside it. The disjoint $C$-paths $a_juQvr$ and $a_{j-1}ya_{j+1}$ have
lengths $2d-4$ and $2$. Their ends alternate on $C$, contrary to
Lemma~\ref{l:2.1}(2).
Thus $A(x)=A(v_1)=A(v_p)$.
\end{claimproof}

Fix $x\in V(H)\setminus V(P)$ and choose $q\in V(C)\setminus T_i$. Then
$N_G(q)\setminus V(C)\subseteq\{v_1,\ldots,v_{p-1}\}$.
We also have $N_G(v_1)\subseteq V(P)\cup V(C)$. Otherwise, we could
insert a neighbour of $v_1$ outside $V(P)\cup V(C)$ immediately before
$v_1$ and join it to a vertex of $T_i$ to obtain a longer $C$-path.

If $k\in\{2,\ldots,p\}$ and $v_1v_k$ is an edge, then $qv_{k-1}$
is not an edge. Otherwise, the $C$-path $qv_{k-1}Pv_1v_kPv_pa_i$
together with $a_{i-1}xa_{i+1}$ would give two disjoint $C$-paths with
alternating ends and total length $\ell+2>2d-4$, contrary to Lemma~\ref{l:2.1}(2).

\Needspace{9\baselineskip}
Thus no predecessor on $P$ of a vertex in $N_H(v_1)$ is adjacent to $q$.
It follows that
\[
 |N_G(q)\cap V(H)|\le (p-1)-d_H(v_1)\le (p-1)-(d-|A(v_1)|).
\]
Since $C$ is chordless, we have $|N_G(q)\cap V(H)|\ge d-2$. Hence
\[
 d-2\le \ell-2-d+|A(v_1)|.
\]
By Claim~\ref{cl:4.2.1}, the right-hand side is $d-4$ if $\ell=2d-3$ and
$d-3$ if $\ell=2d-4$, a contradiction in either case.
\end{proof}

\Needspace{7\baselineskip}
Lemmas~\ref{l:3.1}, \ref{l:4.1} and~\ref{l:4.2} prove Proposition~\ref{prop:main},
which implies Theorem~\ref{thm:main}.

\section*{Declaration of AI use}
The initial draft of this paper was written by the authors.
AI was used to check the proofs and proofread the manuscript,
during which a few minor gaps in the proofs were identified.
Based on their interactions with AI, the authors refined the
language and added some previous references. All authors have read
the manuscript in its entirety and take full responsibility
for the correctness of the results presented in this paper. 

\newcommand{\doi}[1]{\href{https://doi.org/#1}{DOI}}

\phantomsection

\end{document}